\documentclass[12pt, reqno]{amsart}
\usepackage{amsmath, amsthm, amscd, amsfonts, amssymb, graphicx, color, enumerate}
\usepackage[bookmarksnumbered, colorlinks, plainpages]{hyperref}
\usepackage[all,cmtip]{xy}
\usepackage{mathrsfs}
\hypersetup{colorlinks=true,linkcolor=red, anchorcolor=green, citecolor=cyan, urlcolor=red, filecolor=magenta, pdftoolbar=true}

\allowdisplaybreaks[4]

\newtheorem{theorem}{Theorem}[section]

\theoremstyle{definition}

\numberwithin{equation}{section}

\begin{document}
\setcounter{page}{1}

\title[Jordan ternary derivations]{Jordan ternary derivations of triangular algebras}

\author[L. Liu]{Lei Liu$^{*}$}

\address{School of Mathematics and Statistics, Xidian University, Xi'an 710126, P.R. China.}

\email{\textcolor[rgb]{0.00,0.00,0.84}{leiliu@mail.xidian.edu.cn}}

\author[K. Li]{Kaipeng Li}

\address{School of Mathematics and Statistics, Xidian University, Xi'an 710126, P.R. China.}

\email{\textcolor[rgb]{0.00,0.00,0.84}{likaipeng1997@126.com}}

\makeatletter
\@namedef{subjclassname@2020}{\textup{2020} Mathematics Subject Classification}
\makeatother


\date{Received: xxxxxx; Revised: yyyyyy; Accepted: zzzzzz.
\newline \indent $^{*}$ Corresponding author}

\begin{abstract}
Let $\mathcal{A}$ be a triangular algebra. We prove that, under some mild conditions, if $\delta$, $\tau$: $\mathcal{A}\rightarrow \mathcal{A}$ are linear maps satisfying
$\delta(A)B+B\delta(A)+A\tau(B)+\tau(B)A=0$
for any $A, B\in \mathcal{A}$ with $AB+BA=0$. Then there exists an unique linear map $\gamma$: $\mathcal{A}\rightarrow\mathcal{A}$ such that $(\gamma, ~\delta, ~\tau)\in Tder (\mathcal{A})$.
The result is then applied to characterize the local centralizers of triangular algebras.
\end{abstract} \maketitle

\section{Introduction}

Let $\mathcal{U}$ be an associative algebra. Recall that a triple of linear maps ($\gamma$, $\delta$, $\tau$) from $\mathcal{U}$ into itself is called a ternary derivation if $\gamma(AB)=\delta(A)B+A\tau(B)$
for all $A, B\in\mathcal{U}$. The set of all ternary derivations of $\mathcal{U}$ is denoted by $Tder(\mathcal{U})$. This conception unifies several well known notions. It is clear that $\gamma$ is a derivation if $\gamma=\delta=\tau$; is a generalized derivation if $\gamma=\tau$. The notion of ternary derivation was introduced by Jimenez-Gestal and Perez-Izquierdo in \cite{jp2}. They characterized ternary derivations of the generalized Cayley-Dickson algebras over a field of characteristic not $2$ and $3$.  Jimenez-Gestal and Perez-Izquierdo also gave in \cite{jp} a characterization of ternary derivations on finite-dimensional real division algebras. In \cite{sh}, Shestakov described ternary derivations of separable associative and Jordan algebras. Later, ternary derivations are defined and studied on nonassociative algebras in \cite{sh2,zs}.

In general there are two directions in the study of the local actions of maps of operator algebras. One is the well known local mappings problem, such as local derivations and local automorphisms (for example, see \cite{hl,ka,ls,ll3} and references therein).
The other direction is to study conditions under which maps of operator algebras can be completely determined by the action on some sets of operators (for example, see \cite{ah,bg,br,ll,lj,qh1,qh2,xwf} and references therein). Recently, Fo\v{s}ner and Ghahramani \cite{gh} study the ternary derivations of nest algebras in this direction. It was proved that if $\delta$, $\tau$ are linear maps of nest algebras satisfying $\delta(A)B+A\tau(B)=0$ for all $A, B \in \mathcal{A}$ whenever $AB=0$, then there exists an unique map $\gamma$ such that ($\gamma$, $\delta$, $\tau$) is a ternary derivation of nest algebras.

Motivated by this, we can introduce a conception of Jordan ternary derivations. A triple of linear maps ($\gamma$, $\delta$, $\tau$) from algebra $\mathcal{U}$ into itself is called a Jordan ternary derivation if $\gamma(AB+BA)=\delta(A)B+B\delta(A)+A\tau(B)+\tau(B)A$ for all $A, B\in\mathcal{U}$. It is natural to ask:
What is the structure of Jordan ternary derivations? The purpose of the present
article is to characterize the Jordan ternary derivations through Jordan zero product on triangular algebras.

The triangular algebras were firstly introduced in \cite{ch1} and then studied by many authors (see \cite{bg,ch2,xwf}).
Let $\mathcal{A}_{11}$ and $\mathcal{A}_{22}$ be unital algebras over a commutative ring $\mathcal{R}$, and $\mathcal{A}_{12}$ be an ($\mathcal{A}_{11}$, $\mathcal{A}_{22}$)-bimodule, which is faithful as a left $\mathcal{A}_{11}$-module and also as a right $\mathcal{A}_{22}$-module, that is,
for any $A\in\mathcal{A}_{11}$ and $B\in\mathcal{A}_{22}$, $A\mathcal{A}_{12}=\mathcal{A}_{12}B=\{0\}$ imply
$A=0$ and $B=0$, respectively.
The $\mathcal{R}$-algebra
$$
\mathcal{A}=Tri(\mathcal{A}_{11}, \mathcal{A}_{12}, \mathcal{A}_{22})
=\{\left(
\begin{array}{ccc}
X \ \ & Y\\0\ \ & Z\\
\end{array}
\right): X\in \mathcal{A}_{11}, ~Y\in \mathcal{A}_{12}, ~Z\in \mathcal{A}_{22}\},
$$
under the usual matrix operations will be called a triangular algebra.

Throughout this article, $\mathcal{A}=Tri(\mathcal{A}_{11}, \mathcal{A}_{12}, \mathcal{A}_{22})$ denotes a triangular algebra, where $\mathcal{A}_{11}$ and $\mathcal{A}_{22}$ are unital algebras over a 2-torsion free commutative ring $\mathcal{R}$ with unit $I_{1}$
and $I_{2}$, respectively, and $\mathcal{A}_{12}$ is a faithful ($\mathcal{A}_{11}$, $\mathcal{A}_{22}$)-bimodule. Denote by $\mathcal{Z}(\mathcal{A})$ the center of $\mathcal{A}$.

\section{Result and proof}

In this section, we consider the question of characterizing Jordan ternary derivations by
action at Jordan zero product on triangular algebras. The following is our main result.
\begin{theorem}\label{thm1}

Let $\mathcal{A}$ be a triangular algebra, and $\delta$, $\tau$: $\mathcal{A}\rightarrow \mathcal{A}$ be linear maps satisfying
$$
\delta(A)B+B\delta(A)+A\tau(B)+\tau(B)A=0
$$
for any $A, B\in \mathcal{A}$ with $AB+BA=0$. Then there exists an unique linear map $\gamma$: $\mathcal{A}\rightarrow\mathcal{A}$ such that $(\gamma, ~\delta, ~\tau)\in Tder (\mathcal{A})$.
\end{theorem}

Since $\delta$ and $\tau$ are linear, for any
$D=\begin{pmatrix}
		L& M\\
		0 & N\\
	\end{pmatrix}\in\mathcal{A},$
we can write
$$
\delta(D)=\begin{pmatrix}
		f_{11}^\delta(L)+g_{11}^\delta(M)+h_{11}^\delta(N) & f_{12}^\delta(L)+g_{12}^\delta(M)+h_{12}^\delta(N)\\
		0 & f_{22}^\delta(L)+g_{22}^\delta(M)+h_{22}^\delta(N)\\
	\end{pmatrix}
$$
and
$$
\tau(D)=\begin{pmatrix}
		f_{11}^\tau(L)+g_{11}^\tau(M)+h_{11}^\tau(N) & f_{12}^\tau(L)+g_{12}^\tau(M)+h_{12}^\tau(N)\\
		0 & f_{22}^\tau(L)+g_{22}^\tau(M)+h_{22}^\tau(N)\\
	\end{pmatrix},
$$
where $f_{ij}:\mathcal{A}_{11}\rightarrow\mathcal{A}_{ij}$, $g_{ij}:\mathcal{A}_{12}\rightarrow\mathcal{A}_{ij}$ and $h_{ij}:\mathcal{A}_{22}\rightarrow\mathcal{A}_{ij}$ are linear maps, $1\leq i<j\leq 2$.

\begin{proof}[Proof of Theorem \ref{thm1}]
In the following we will prove the theorem by checking several claims.

{\bf Claim 1.}\ \
{\it For any $X\in\mathcal{A}_{11}$ and $W\in\mathcal{A}_{22}$ the following is true:

(i) $f_{12}^\delta(X)W+Xh_{12}^\tau(W)=0$;
		
(ii) $f_{12}^\tau(X)W+Xh_{12}^\delta(W)=0;$
		
(iii) $h_{11}^\tau(W)=h_{11}^\delta(W)=0$;

(iv)$f_{22}^\delta(X)=f_{22}^\tau(X)=0$.}

For any $X\in\mathcal{A}_{11}$ and $W\in\mathcal{A}_{22}$, set $A=\begin{pmatrix}
		X & 0\\
		0 & 0\\
	\end{pmatrix}$ and
$B=\begin{pmatrix}
		0 & 0\\
		0 & W\\
	\end{pmatrix}$.
Then $AB+BA=0$, and we have
	\begin{align*}
		0=&\delta(A)B+B\delta(A)+A\tau(B)+\tau(B)A\\
		=& \begin{pmatrix}
			f_{11}^\delta(X) & f_{12}^\delta(X)\\
			0 & f_{22}^\delta(X)\\
		\end{pmatrix}
		\begin{pmatrix}
			0 & 0\\
			0 & W\\
		\end{pmatrix}
		+
		\begin{pmatrix}
			0 & 0\\
			0 & W\\
		\end{pmatrix}
		\begin{pmatrix}
			f_{11}^\delta(X) & f_{12}^\delta(X)\\
			0 & f_{22}^\delta(X)\\
		\end{pmatrix}
		\\&+\begin{pmatrix}
			X & 0\\
			0 & 0\\
		\end{pmatrix}
		\begin{pmatrix}
			h_{11}^\tau(W) & h_{12}^\tau(W)\\
			0 & h_{22}^\tau(W)\\
		\end{pmatrix}+\begin{pmatrix}
			h_{11}^\tau(W) & h_{12}^\tau(W)\\
			0 & h_{22}^\tau(W)\\
		\end{pmatrix}
		\begin{pmatrix}
			X & 0\\
			0 & 0\\
		\end{pmatrix}\\
		=&\begin{pmatrix}
			h_{11}^\tau(W)X+Xh_{11}^\tau(W) & f_{12}^\delta(X)W+Xh_{12}^\tau(W)\\
			0 & f_{22}^\delta(X)W+Wf_{22}^\delta(X)\\
		\end{pmatrix}.
	\end{align*}
It follows from the matrix equation that
$$
f_{12}^\delta(X)W+Xh_{12}^\tau(W)=0,
$$
proving statement (i).
Let $X=I_{1}$ in $h_{11}^\tau(W)X+Xh_{11}^\tau(W)=0$, we get $h_{11}^\tau(W)=0$ for all $W\in\mathcal{A}_{22}$. Let $W=I_{2}$ in $f_{22}^\delta(X)W+Wf_{22}^\delta(X)=0$, we have $f_{22}^\delta(X)=0$ for all $X\in\mathcal{A}_{11}$.

Similarly, considering
$A=\begin{pmatrix}
		0 & 0\\
		0 & W\\
	\end{pmatrix}$
and
$B=\begin{pmatrix}
		X & 0\\
		0 & 0\\
	\end{pmatrix}$,
one can verify $f_{12}^\tau(X)W+Xh_{12}^\delta(W)=0$, $h_{11}^\delta(W)=0$ and $f_{22}^\tau(X)=0$ for all $X\in\mathcal{A}_{11}$ and $W\in\mathcal{A}_{22}$.

{\bf Claim 2.}\ \ {\it $g_{ii}^\tau(Y)=g_{ii}^\delta(Y)=0,$ $i=1,2$ for all $Y\in\mathcal{A}_{12}$.}

For any $Y\in\mathcal{A}_{12}$, let
$A=\begin{pmatrix}
		I_{1} & Y\\
		0 & 0\\
	\end{pmatrix}$
and
	$B=\begin{pmatrix}
		0 & Y\\
		0 & -I_{2}\\
	\end{pmatrix}.$
Then $AB+BA=0$. It follows from Claim 1(iii)-(iv) that
	\begin{align*}
		0=&\delta(A)B+B\delta(A)+A\tau(B)+\tau(B)A\\
		=&\begin{pmatrix}
			f_{11}^\delta(I_{1})+g_{11}^\delta(Y) & f_{12}^\delta(I_{1})+g_{12}^\delta(Y)\\
			0 & g_{22}^\delta(Y)\\
		\end{pmatrix}
		\begin{pmatrix}
			0 & Y\\
			0 & -I_{2}\\
		\end{pmatrix}
		\\&+
		\begin{pmatrix}
			0 & Y\\
			0 & -I_{2}\\
		\end{pmatrix}
		\begin{pmatrix}
			f_{11}^\delta(I_{1})+g_{11}^\delta(Y) & f_{12}^\delta(I_{1})+g_{12}^\delta(Y)\\
			0 & g_{22}^\delta(Y)\\
		\end{pmatrix}\\&+
		\begin{pmatrix}
			g_{11}^\tau(Y) & g_{12}^\tau(Y)-h_{12}^\tau(I_{2})\\
			0 &g_{22}^\tau(Y)-h_{22}^\tau(I_{2})\\
		\end{pmatrix}
		\begin{pmatrix}
			I_{1} & Y\\
			0 & 0\\
		\end{pmatrix}\\&+
		\begin{pmatrix}
			I_{1} & Y\\
			0 & 0\\
		\end{pmatrix}
		\begin{pmatrix}
			g_{11}^\tau(Y) & g_{12}^\tau(Y)-h_{12}^\tau(I_{2})\\
			0 &g_{22}^\tau(Y)-h_{22}^\tau(I_{2})\\
		\end{pmatrix}\\
		=&\begin{pmatrix}
			2g_{11}^\tau(Y) & \ast\\
			0 & -2g_{22}^\delta(Y)\\
		\end{pmatrix}.
	\end{align*}
Consequently, $g_{11}^\tau(Y)=g_{22}^\delta(Y)=0$ for all $Y\in\mathcal{A}_{12}$.

Similarly, considering
$A=\begin{pmatrix}
		0 & Y\\
		0 & -I_{2}\\
	\end{pmatrix}$,
$B=\begin{pmatrix}
		I_{1} & Y\\
		0 & 0\\
	\end{pmatrix}$ and using similar arguments as earlier, we get $g_{11}^\delta(Y)=g_{22}^\tau(Y)=0$ hold for all $Y\in\mathcal{A}_{12}$, proving the claim.
	
{\bf Claim 3.}\ \ {\it The following statements hold:

(i) $g_{12}^\delta(XY)=f_{11}^\delta(X)Y+Xg_{12}^\tau(Y)-XYh_{22}^\tau(I_{2})$ for all $X\in\mathcal{A}_{11}$ and $Y\in\mathcal{A}_{12}$;

(ii) $g_{12}^\tau(XY)=f_{11}^\tau(X)Y+Xg_{12}^\delta(Y)-XYh_{22}^\delta(I_{2})$ for all $X\in\mathcal{A}_{11}$ and $Y\in\mathcal{A}_{12}$.}

For any $X\in\mathcal{A}_{11}$ and $Y\in\mathcal{A}_{12}$, let
$A=\begin{pmatrix}
		X & XY\\
		0 & 0\\
	\end{pmatrix}$
and
	$B=\begin{pmatrix}
		0 & Y\\
		0 & -I_{2}\\
	\end{pmatrix}.$
Then $AB+BA=0$. Thus, by Claim 1-2, we have
	\begin{align*}
		0=&\delta(A)B+B\delta(A)+A\tau(B)+\tau(B)A\\
		=&\begin{pmatrix}
			f_{11}^\delta(X) & f_{12}^\delta(X)+g_{12}^\delta(XY)\\
			0 & 0\\
		\end{pmatrix}
		\begin{pmatrix}
			0 & Y\\
			0 & -I_{2}\\
		\end{pmatrix}
		\\&+
		\begin{pmatrix}
			0 & Y\\
			0 & -I_{2}\\
		\end{pmatrix}
		\begin{pmatrix}
			f_{11}^\delta(X) & f_{12}^\delta(X)+g_{12}^\delta(XY)\\
			0 & 0\\
		\end{pmatrix}\\&+
		\begin{pmatrix}
			0 & g_{12}^\tau(Y)-h_{12}^\tau(I_{2})\\
			0 &-h_{22}^\tau(I_{2})\\
		\end{pmatrix}
		\begin{pmatrix}
			X & XY\\
			0 & 0\\
		\end{pmatrix}\\&+
		\begin{pmatrix}
			X & XY\\
			0 & 0\\
		\end{pmatrix}
		\begin{pmatrix}
			0 & g_{12}^\tau(Y)-h_{12}^\tau(I_{2})\\
			0 &-h_{22}^\tau(I_{2})\\
		\end{pmatrix}\\
		=&\begin{pmatrix}
			0 & f_{11}^\delta(X)Y-g_{12}^\delta(XY)+Xg_{12}^\tau(Y)-XYh_{22}^\tau(I_{2})\\
			0 & 0\\
		\end{pmatrix}.
	\end{align*}
It follows from the matrix equation that
$$
g_{12}^\delta(XY)=f_{11}^\delta(X)Y+Xg_{12}^\tau(Y)-XYh_{22}^\tau(I_{2}).
$$

With the similar argument, one can get
$$
g_{12}^\tau(XY)=f_{11}^\tau(X)Y+Xg_{12}^\delta(Y)-XYh_{22}^\delta(I_{2})
$$
by considering
$A=\begin{pmatrix}
		0 & Y\\
		0 & -I_{2}\\
	\end{pmatrix}$ and
$B=\begin{pmatrix}
		X & XY\\
		0 & 0\\
	\end{pmatrix}$
for all $X\in\mathcal{A}_{11}$ and $Y\in\mathcal{A}_{12}$.

{\bf Claim 4.}\ \ {\it The following statements hold:

(i) $g_{12}^\tau(YW)=Yh_{22}^\tau(W)+g_{12}^\delta(Y)W-f_{11}^\delta(I_{1})YW$
for all $Y\in\mathcal{A}_{12}$ and $W\in\mathcal{A}_{22}$;

(ii) $g_{12}^\delta(YW)=Yh_{22}^\delta(W)+g_{12}^\tau(Y)W-f_{11}^\tau(I_{1})YW$
for all $Y\in\mathcal{A}_{12}$ and $W\in\mathcal{A}_{22}$.}
		
For any $Y\in\mathcal{A}_{12}$ and $W\in\mathcal{A}_{22}$, set
$A=\begin{pmatrix}
		I_{1} & Y\\
		0 & 0\\
	\end{pmatrix}$ and
$B=\begin{pmatrix}
		0 & YW\\
		0 & -W\\
	\end{pmatrix}.$
Then $AB+BA=0$. By Claim 1-2, we have
	\begin{align*}
		0=&\delta(A)B+B\delta(A)+A\tau(B)+\tau(B)A\\
		=&\begin{pmatrix}
			f_{11}^\delta(I_{1}) & f_{12}^\delta(I_{1})+g_{12}^\delta(Y)\\
			0 & 0\\
		\end{pmatrix}
		\begin{pmatrix}
			0 & YW\\
			0 & -W\\
		\end{pmatrix}\\
		&+
		\begin{pmatrix}
			0 & YW\\
			0 & -W\\
		\end{pmatrix}
		\begin{pmatrix}
			f_{11}^\delta(I_{1}) & f_{12}^\delta(I_{1})+g_{12}^\delta(Y)\\
			0 & 0\\
		\end{pmatrix}
		\\&+\begin{pmatrix}
			I_{1} & Y\\
			0 & 0\\
		\end{pmatrix}
		\begin{pmatrix}
			0 & g_{12}^\tau(YW)-h_{12}^\tau(W)\\
			0 & -h_{22}^\tau(W)\\
		\end{pmatrix}\\
        &+\begin{pmatrix}
			0 & g_{12}^\tau(YW)-h_{12}^\tau(W)\\
			0 & -h_{22}^\tau(W)\\
		\end{pmatrix}
		\begin{pmatrix}
			I_{1} & Y\\
			0 & 0\\
		\end{pmatrix}\\
		=&\begin{pmatrix}
			0 & f_{11}^\delta(I_{1})YW-g_{12}^\delta(Y)W+g_{12}^\tau(YW)-Yh_{22}^\tau(W)\\
			0 & 0\\
		\end{pmatrix}.
	\end{align*}
This leads to $g_{12}^\tau(YW)=Yh_{22}^\tau(W)+g_{12}^\delta(Y)W-f_{11}^\delta(I_{1})YW$
for all $Y\in\mathcal{A}_{12}$ and $W\in\mathcal{A}_{22}$, proving statement (i).

Similarly, for any $Y\in\mathcal{A}_{12}$ and $W\in\mathcal{A}_{22}$, considering $A=\begin{pmatrix}
		0 & YW\\
		0 & -W\\
	\end{pmatrix}$ and
$B=\begin{pmatrix}
		I_{1} & Y\\
		0 & 0\\
	\end{pmatrix}$, we arrive at
$g_{12}^\delta(YW)=Yh_{22}^\delta(W)+g_{12}^\tau(Y)W-f_{11}^\tau(I_{1})YW.$

{\bf Claim 5.}\ \ {\it
$f_{11}^\delta(XU)+XUf_{11}^\tau(I_{1})=f_{11}^\delta(X)U+Xf_{11}^\tau(X)$ for all $X, U\in\mathcal{A}_{11}$.}
	
For any $X, U\in\mathcal{A}_{11}$ and $Y\in\mathcal{A}_{12}$, on the one hand, by Claim 3(i), we get
$$
g_{12}^\delta(XUY)=f_{11}^\delta(XU)Y+XUg_{12}^\tau(Y)-XUYh_{22}^\tau(I_{2}).
$$
On the other hand,
$$
g_{12}^\delta(XUY)\\=f_{11}^\delta(X)UY+Xg_{12}^\tau(UY)-XUYh_{22}^\tau(I_{2}).
$$	
Comparing these two equations, we obtain
$$
f_{11}^\delta(XU)Y=f_{11}^\delta(X)UY+Xg_{12}^\tau(UY)-XUg_{12}^\tau(Y). \eqno(2.1)
$$
Moreover, for any $X, ~U\in\mathcal{A}_{11}$ and $Y\in\mathcal{A}_{12}$, by Claim 3(ii),	we have
$$
XUf_{11}^\tau(I_{1})Y=XUg_{12}^\tau(Y)+XUYh_{22}^\delta(I_{2})-XUg_{12}^\delta(Y)  \eqno(2.2)
$$
and
$$
Xf_{11}^\tau(U)Y=Xg_{12}^\tau(UY)+XUYh_{22}^\delta(I_{2})-XUg_{12}^\delta(Y).   \eqno(2.3)
$$
Thus, by Eq.(2.1)-(2.2), there holds
$$		f_{11}^\delta(XU)Y+XUf_{11}^\tau(I_{1})Y=f_{11}^\delta(X)UY+Xg_{12}^\tau(UY)
+XUYh_{22}^\delta(I_{2})-XUg_{12}^\delta(Y).
$$
Combining this and Eq.(2.3) reduce to
$$
((f_{11}^\delta(XU)+XUf_{11}^\tau(I_{1})-f_{11}^\delta(X)U-Xf_{11}^\tau(U))Y=0,
$$
which implies
$$
f_{11}^\delta(XU)+XUf_{11}^\tau(I_{1})=f_{11}^\delta(X)U+Xf_{11}^\tau(X)
$$
since $\mathcal{A}_{12}$ is faithful.
	
{\bf Claim 6.}\ \ {\it $h_{22}^\delta(ZW)+ZWh_{22}^\tau(I_{2})=h_{22}^\delta(Z)W+Zh_{22}^\tau(W)$ for all
$Z, ~W\in\mathcal{A}_{22}$.}

We omit the proof as it is similar to the proof of Claim 5.

{\bf Claim 7.}\ \ {\it
$ f_{11}^\delta(X)V+Xg_{12}^\tau(V)+h_{12}^\delta(Z)W+Xf_{12}^\tau(U)+g_{12}^\delta(Y)W+Yh_{22}^\tau(W)
=g_{12}^\delta(XV)+g_{12}^\delta(YW)+h_{12}^\delta(ZW)+XUf_{12}^\tau(I_{1})+XVh_{22}^\tau(I_{2})
+YWh_{22}^\tau(I_{2})$ for all $X, U \in\mathcal{A}_{11}$, $Y, V \in\mathcal{A}_{12}$ and $Z, W \in\mathcal{A}_{22}$.}

By Claim 1(iv), one can easily check that $f_{12}^\tau(I_{1})=-h_{12}^\delta(I_{2})$ and
$f^\tau_{12}(X)=-Xh^\delta_{12}(I_{2})$. Combining the above two equations, we obtain $f^\tau_{12}(X)=Xf^\tau_{12}(I_{1})$.
This yields that
$$
f^\tau_{12}(XU)=Xf^\tau_{12}(U).   \eqno(2.4)
$$
Similarly, one can check that
$$
h^\delta_{12}(ZW)=h^\delta_{12}(Z)W. \eqno(2.5)
$$
For any $Y\in\mathcal{A}_{12}$ and $W \in\mathcal{A}_{22}$, by Claim 4(i), we arrive at
$$
g_{12}^\tau(YW)=YWh_{22}^\tau(I_{2})+g_{12}^\delta(YW)-f_{11}^\delta(I_{1})YW. \eqno(2.6)
$$
Now, we obtain
\begin{align*}
&g_{12}^\delta(XV)+g_{12}^\delta(YW)+h_{12}^\delta(ZW)+XUf_{12}^\tau(I_{1})+XVh_{22}^\tau(I_{2})
+YWh_{22}^\tau(I_{2})
\\=&f_{11}^\delta(X)V+Xg_{12}^\tau(V)+g_{12}^\delta(YW)+h_{12}^\delta(ZW)+XUf_{12}^\tau(I_{1})+YWh_{22}^\tau(I_{2})
\\=&f_{11}^\delta(X)V+Xg_{12}^\tau(V)+g_{12}^\delta(YW)+h_{12}^\delta(Z)W+Xf_{12}^\tau(U)+YWh_{22}^\tau(I_{2})
\\=&f_{11}^\delta(X)V+Xg_{12}^\tau(V)+g_{12}^\tau(YW)+h_{12}^\delta(Z)W+Xf_{12}^\tau(U)+f_{11}^\delta(I_{1})YW
\\=&f_{11}^\delta(X)V+Xg_{12}^\tau(V)+h_{12}^\delta(Z)W+Xf_{12}^\tau(U)+g_{12}^\delta(Y)W+Yh_{22}^\tau(W)
\end{align*}
where we have used Claim 3(i), Eq.(2.4)-(2.5), Eq.(2.6) and Claim 4(i) for each of the four equalities, respectively.

{\bf Claim 8.}\ \ {\it There exists an unique linear map $\gamma$: $\mathcal{A}\rightarrow\mathcal{A}$ such that $(\gamma, ~\delta, ~\tau)\in Tder (\mathcal{A})$.}

Let $\gamma(A)=\delta(A)+A\tau(I)$ for all $A\in\mathcal{A}$. Then ($\gamma$, $\delta$, $\tau$) is a ternary derivation, that is, $\gamma(AB)=\delta(A)B+A\tau(B)$ for all $A, B\in\mathcal{A}$.
Indeed, let $$A=\begin{pmatrix}
	X & Y\\
	0 & Z\\
\end{pmatrix}
and ~~B=\begin{pmatrix}
	U & V\\
	0 & W\\
\end{pmatrix}.$$
Then by Claim 1-2, we have
$$
\delta(A)=\begin{pmatrix}
f_{11}^\delta(X) &f_{12}^\delta(X)+g_{12}^\delta(Y)+h_{12}^\delta(Z)\\
0 & h_{22}^\delta(Z)\\
\end{pmatrix},
$$

$$\tau(B)=\begin{pmatrix}
	f_{11}^\tau(U) & f_{12}^\tau(U)+g_{12}^\tau(V)+h_{12}^\tau(W)\\
	0 & h_{22}^\tau(W)\\
\end{pmatrix},
$$

$$\delta(AB)=\begin{pmatrix}
f_{11}^\delta(XU) &f_{12}^\delta(XU)+g_{12}^\delta(XV)+g_{12}^\delta(YW)+h_{12}^\delta(ZW)\\
0 & h_{22}^\delta(ZW)\\
\end{pmatrix}$$
and
$$
\tau(I)=\begin{pmatrix}
	f_{11}^\tau(I_{1}) & f_{12}^\tau(I_{1})+h_{12}^\tau(I_{2})\\
	0 & h_{22}^\tau(I_{2})\\
\end{pmatrix}.$$
It follows that
\begin{align*}	
&\delta(AB)+AB\tau(I)
\\&=\begin{pmatrix}
	f_{11}^\delta(XU)+XUf_{11}^\tau(I_{1}) & F_{12}\\
	0 & h_{22}^\delta(ZW)+ZWh_{22}^\tau(I_{2})\\
\end{pmatrix}
\end{align*}
where $F_{12}=g_{12}^\delta(XV)+g_{12}^\delta(YW)+h_{12}^\delta(ZW)+XUf_{12}^\tau(I_{1})
+XVh_{22}^\tau(I_{2})+YWh_{22}^\tau(I_{2})$.
On the other hand, we have
\begin{align*}
\delta(A)B+A\tau(B)=&
\begin{pmatrix}
	f_{11}^\delta(X) &f_{12}^\delta(X)+g_{12}^\delta(Y)+h_{12}^\delta(Z)\\
	0 & h_{22}^\delta(Z)\\
\end{pmatrix}
\begin{pmatrix}
	U & V\\
	0 & W\\
\end{pmatrix}
\\&+\begin{pmatrix}
	X & Y\\
	0 & Z\\
\end{pmatrix}
\begin{pmatrix}
	f_{11}^\tau(U) & f_{12}^\tau(U)+g_{12}^\tau(V)+h_{12}^\tau(W)\\
	0 & h_{22}^\tau(W)\\
\end{pmatrix}
\\=&\begin{pmatrix}
	f_{11}^\delta(X)U+Xf_{11}^\tau(X) & K_{12}\\
	0 & h_{22}^\delta(Z)W+Zh_{22}^\tau(W)\\
\end{pmatrix},
\end{align*}
where $K_{12}=f_{11}^\delta(X)V+Xg_{12}^\tau(V)+h_{12}^\delta(Z)W+Xf_{12}^\tau(U)+g_{12}^\delta(Y)W+Yh_{22}^\tau(W)$.
Now, by Claim 5-7, we see that
$\gamma(AB)=\delta(A)B+A\tau(B)$ for all $A, B\in\mathcal{A}$.
	
To complete the proof of the theorem, we only need to show $\gamma$ is unique. Suppose that $\widetilde{\gamma}$ : $\mathcal{A} \rightarrow \mathcal{A}$ is another linear map such that ($\widetilde{\gamma}$, $\delta$, $\tau$)$\in Tder (\mathcal{A})$. By the definition of ternary derivation we see that $\gamma(AB)=\widetilde{\gamma}(AB)$ for all $A, B \in \mathcal{A}$. Hence $\gamma=\widetilde{\gamma}$.
\end{proof}

\section{Application}

In this section, we shall apply Theorem \ref{thm1} to give a characterization of local centralizers on triangular algebras.

\begin{theorem}\label{thm2}

Let $\mathcal{A}$ be a triangular algebra, and $\varphi$: $\mathcal{A}\rightarrow\mathcal{A}$ be a  linear map. Then $\varphi$
satisfies $AB+BA=0\Rightarrow A\varphi(B)+\varphi(B)A=0$ for all $A, B\in \mathcal{A},$ if and only if it has the form $\varphi(A)=AD$ for all $A \in \mathcal{A}$, where $D\in \mathcal{Z}(\mathcal{A})$, that is, $\varphi$ is a centralizer of $\mathcal{A}$.
\end{theorem}

\begin{proof} The ``if'' part is obvious. We only need to prove ``only if'' part.

Suppose $A\varphi(B)+\varphi(B)A=0$ whenever $A, B\in\mathcal{A}$ with $AB+BA=0$. Let $\delta=0$.  Then, by Theorem \ref{thm1}, we see that there exists a linear map $\gamma$: $\mathcal{A}\rightarrow\mathcal{A}$ such that ($\gamma$, $\delta$, $\varphi$) $\in$ $Tder(\mathcal{A}$). It follows that $\gamma(AB)=A\varphi(B)$ for all A, B $\in \mathcal{A}$. Hence $\gamma=\varphi$. By setting $D=\varphi(I)$, we have $\varphi(A)=AD$ for all $A\in\mathcal{A}$.

On the other hand, with the similar argument as above, we have ($\gamma$, $\varphi$, $\delta$) $\in$ $Tder(\mathcal{A}$) and $\varphi(A)=DA$ for all $A\in\mathcal{A}$. Hence $D\in \mathcal{Z}(\mathcal{A})$.	
\end{proof}

Recall that a linear map $\psi$: $\mathcal{A}\rightarrow\mathcal{A}$ is called a
local centralizer if for every $A\in\mathcal{A}$ there exists a centralizer $\psi_{A}$ of $\mathcal{A}$, depending on $A$, such that $\psi(A)=\psi_{A}(A)$. In the pioneer paper \cite{ll2}, the first author obtained the following result.

\begin{theorem}
Let $\beta$ be a non-trivial nest in an arbitrary factor von Neumann algebra $\mathcal{M}$. Then every norm continuous linear local centralizer from the nest subalgebra $\mathrm{alg}_{\mathcal{M}}\beta$ into $\mathcal{M}$ is necessarily a centralizer.
\end{theorem}

In this article, we generalized the above characterization of local centralizers on
nest subalgebras to those on triangular algebras. We obtained the following theorem.

\begin{theorem}\label{thm3}
Let $\mathcal{A}$ be a triangular algebra. If $\psi$ is a local centralizer of $\mathcal{A}$, then $\psi$ is a centralizer of $\mathcal{A}$.
\end{theorem}

\begin{proof}
Since $\psi$ is a local centralizer of $\mathcal{A}$, there exists a centralizer $\psi_{B}$ of $\mathcal{A}$ such that $\psi(B)=\psi_{B}(B)$ for every $B\in\mathcal{A}$. It follows that
\begin{eqnarray*}
&&A\psi(B)+\psi(B)A\\
&&=A\psi_{B}(B)+\psi_{B}(B)A\\
&&=\psi_{B}(AB+BA)\\
&&=0
\end{eqnarray*}
whenever $A, B\in\mathcal{A}$ with $AB+BA=0$. Thus, by Theorem \ref{thm2}, we see that $\psi$ is a centralizer of $\mathcal{A}$.
\end{proof}

{\bf Acknowledgement} This work is supported by the Natural Science Basic Research Program of Shaanxi Province (Program No. 2025JC-YBMS-024).

{\bf Author Contributions} All authors share credit for this work equally.

{\bf Data Availability} No datasets were generated or analysed during the current study.

{\bf Declarations}

{\bf Conflict of interest} The authors declare no competing interests.

\bibliographystyle{amsplain}

\end{document}